\documentclass[twoside]{article}
\usepackage{amsmath,amsthm,amssymb}
\usepackage{newtxtext,newtxmath}
\usepackage[text={13cm,20cm},centering,paperwidth=16.96cm,paperheight=23.96cm]{geometry}
\usepackage[fontsize=11pt]{scrextend}
\usepackage[hyperfootnotes=false,colorlinks=true,allcolors=blue]{hyperref}

\makeatletter
\def\smallunderbrace#1{\mathop{\vtop{\m@th\ialign{##\crcr
   $\hfil\displaystyle{#1}\hfil$\crcr
   \noalign{\kern3\p@\nointerlineskip}%
   \tiny\upbracefill\crcr\noalign{\kern3\p@}}}}\limits}
\makeatother
\allowdisplaybreaks

\def\titlerunning#1{\gdef\titrun{#1}}

\makeatletter
\def\author#1{\gdef\autrun{\def\and{\unskip, }#1}\gdef\@author{#1}}

\makeatother

\def\email#1{\href{mailto:#1}{#1}}
\def\subjclass#1{\par\bigskip\noindent\textbf{Mathematics Subject Classification 2020.} #1}
\def\keywords#1{\par\smallskip\noindent\textbf{Keywords.} #1}

\newenvironment{dedication}{\itshape\center}{\par\medskip}
\newenvironment{acknowledgments}{\bigskip\small\noindent\textit{Acknowledgments.}\enspace}{\par}

\newtheorem{theorem}{Theorem}[section]
\newtheorem{corollary}[theorem]{Corollary}
\newtheorem{lemma}[theorem]{Lemma}

\theoremstyle{remark}
\newtheorem{remark}[theorem]{Remark}
\newtheorem{example}[theorem]{Example}

\newcommand{\C}{\mathbb C}
\newcommand{\N}{\mathbb N}
\newcommand{\R}{\mathbb R}

\newcommand{\rank}{\operatorname{rank}}
\newcommand{\tr}{\operatorname{tr}}
\newcommand{\Hess}{\operatorname{Hess}}

\begin{document}
\titlerunning{3D complex eikonal equations}
\title{\textbf{Entire solutions of three-dimensional complex eikonal equations and beyond}}

\author{Qi Han$^\dag$ \and Jingbo Liu$^\ddag$}
\date{}
\maketitle
\markboth{Qi Han, Jingbo Liu}{\titrun}

\begin{dedication}
$^{\dag,\ddag}$Department of Computational, Engineering, and Mathematical Sciences\\
Texas A\&M University--San Antonio, San Antonio, Texas 78224, USA\\
$^{\ddag}$Department of Mathematics\\
University of Texas at San Antonio, San Antonio, Texas 78249, USA\\
E-mail: \email{qhan@tamusa.edu}; \email{jingbo.liu@utsa.edu, jliu@tamusa.edu}
\end{dedication}

\begin{abstract}
We classify all nonconstant entire solutions in $\C^3$ of $\sum^3_{j=1}u^2_{z_j}=u^h$ with $h$ a nonnegative integer.
We give an elementary proof, valid in arbitrary dimensions, that the existence of nonconstant entire solutions requires $h\in\{0,1,2\}$.
Up to complex orthogonal affine changes of coordinates and for an entire function $F$ on $\C$, not identically zero when $h=2$, the solutions are $z_1+F(z_2+iz_3)$ for $h=0$, $\frac{1}{4}(z_1+F(z_2+iz_3))^2$ or $\frac{1}{4}\sum^r_{j=1}z^2_j$ with $r\in\{2,3\}$ for $h=1$, and $e^{z_1}F(z_2+iz_3)$ for $h=2$.
The proofs combine algebraic properties of Hessian matrices with the method of characteristics.
We further characterize the solutions admitting entire square roots when $h=1$.
For $h\in\{0,1,2\}$, we observe necessary and sufficient conditions for affine equivalence of entire solutions, show that affine equivalence coincides with complex orthogonal affine equivalence, and completely classify nonconstant polynomial solutions up to affine equivalence.


\end{abstract}

\section{Introduction and main results}\label{Sec1}
The eikonal equation is a fundamental nonlinear first-order partial differential equation arising in classical geometrical optics.
Complex-valued solutions of eikonal equations on real domains also arise in generalizations of geometrical optics; see Magnanini--Talenti \cite{MT1,MT2} for investigations into their existence and qualitative properties.
The classical real eikonal equation exhibits a strong rigidity: every globally defined differentiable real-valued solution in $\R^n$ of $\sum^n_{j=1}u^2_{x_j}=1$ is affine; see Caffarelli--Crandall \cite{CC} for a more general classification of almost global solutions.

In the complex setting, Khavinson \cite{dK1} noted every entire solution of the eikonal equation in $\C^2$ is affine, and Hemmati \cite{jeH} later proved a more general rigidity result for certain first-order nonlinear partial differential equations in $\C^2$.
For related study of complex analytic solutions of Fermat-type partial differential equations, we refer to Saleeby \cite{egS}, Li \cite{bqL1,bqL2}, Han \cite{qH1}, and the references therein.

In contrast to the cases of $\R^n$ and $\C^2$, nonlinear entire solutions of the complex eikonal equation exist in complex dimensions of three and higher; see Johnsson \cite{gJ}, Khavinson \cite{dK1,dK2}, and Khavinson--Lundberg \cite{KL}.
For instance, $z_1+F(z_2+iz_3)$ (see \cite{dK1}) is a solution in $\C^3$ for every entire function $F$ on $\C$.
Complex dimension three is thus the first dimension in which affine rigidity breaks down, naturally raising the question of the precise structure of all entire solutions in this dimension.
Khavinson \cite[Corollary~1]{dK2} classified all homogeneous polynomial solutions of the null eikonal equation in $\C^3$.
Li \cite{bqL1} showed that every entire solution $u$ in $\C^n$ of $\sum^n_{j=1}u^m_{z_j}=1$ has $u_{z_j}\equiv c\neq0$ for some $j$ if $m>n(n-1)$, but not necessarily if $m=2$ and $n=3$.

The family of partial differential equations $\sum^n_{j=1}u^m_{z_j}=u^h$ was considered in the broader framework of Waring-type partial differential equations by Han \cite{qH2}.
In the present work, we focus on the case $m=2$ and $n=3$, namely,
\begin{equation}\label{Eq1}
u^2_{z_1}+u^2_{z_2}+u^2_{z_3}=u^h,\qquad h\in\N,
\end{equation}
using the convention $u^0=1$.
The necessity of $h\leq2$ for the existence of nonconstant entire solutions follows from a more general result of Han \cite[Theorem~1.8]{qH2} based on Nevanlinna theory.
Here, we provide an elementary proof of this restriction, valid in arbitrary dimensions, using the method of characteristics (cf.~Caffarelli--Crandall \cite[Lemma~2.2]{CC}) and the identity theorem.
Our results provide a complete representation of entire solutions of \eqref{Eq1} for each admissible exponent $h\in\{0,1,2\}$, along with their classification up to affine equivalence.

In this work, vectors are viewed as column vectors, and $a^Tb=\sum^n_{j=1}a_jb_j$ denotes the standard bilinear form on $\C^n$, rather than the Hermitian inner product.
An $n\times n$ complex matrix $Q$ is said to be complex orthogonal if $Q^TQ=I_n$.
A direct application of the chain rule shows that equation \eqref{Eq1} is invariant under complex orthogonal affine changes of coordinates $z=Qw+a$, where $Q^TQ=I_3$ and $a\in\C^3$.

Two functions $u$ and $v$ on $\C^3$ are said to be affine equivalent when $v=u\circ\mathcal{T}$ for some invertible complex affine map $\mathcal{T}$, and complex orthogonally affine equivalent if the linear part of $\mathcal{T}$ can be chosen to be complex orthogonal.

\begin{theorem}\label{Thm1.1}
Let $h$ be a nonnegative integer.
Equation \eqref{Eq1} admits a nonconstant entire solution in $\C^3$ if and only if $h\in\{0,1,2\}$.
In suitable complex orthogonal affine coordinates, all such solutions are given by the following forms:
\begin{enumerate}
\item If $h=0$, then
\begin{equation}\label{Eq2}
u(z)=z_1+F(z_2+iz_3).
\end{equation}
\item If $h=1$, then
\begin{equation}\label{Eq3}
u(z)=\frac{1}{4}(z_1+F(z_2+iz_3))^2,
\end{equation}
or
\begin{equation}\label{Eq4}
u(z)=\frac{1}{4}\sum^r_{j=1}z^2_j,\qquad r\in\{2,3\}.
\end{equation}
\item If $h=2$, then
\begin{equation}\label{Eq5}
u(z)=e^{z_1}F(z_2+iz_3).
\end{equation}
\end{enumerate}
Here, $F$ is an entire function on $\C$, with $F\not\equiv0$ in \eqref{Eq5}.
For $h\geq1$, the only constant solution is $u\equiv0$, whereas for $h=0$, there is no constant solution.
\end{theorem}

In the original coordinates, the forms \eqref{Eq2}, \eqref{Eq3}, and \eqref{Eq5} can be equivalently written as $\sigma^Tz+F(\tau^Tz)$, $\frac{1}{4}(\sigma^Tz+F(\tau^Tz))^2$, and $e^{\sigma^Tz}F(\tau^Tz)$, respectively, with $\sigma,\tau\in\C^3$ two nonzero constant vectors satisfying
\begin{equation}\label{Eq6}
\sigma^T\sigma=1,\quad\sigma^T\tau=0,\quad\tau^T\tau=0.
\end{equation}
The form \eqref{Eq4} can be equivalently expressed as $\frac{1}{4}(z-a)^TP(z-a)$, with $a\in\C^3$ and $P$ a symmetric idempotent matrix of rank $r\in\{2,3\}$.
When $h=1$, the nonzero solutions admitting an entire square root are precisely those of the form \eqref{Eq3}, and the remaining nonzero solutions are of the form \eqref{Eq4}.

The representations in Theorem~\ref{Thm1.1} naturally raise the question of when two entire solutions of \eqref{Eq1} can be affine equivalent.
The following theorem provides a complete answer for each case and, in particular, shows that affine equivalence coincides with complex orthogonal affine equivalence.

\begin{theorem}\label{Thm1.2}
Let $F$ and $G$ be entire functions on $\C$, neither identically zero when $h=2$, and write $w:=z_2+iz_3$.
For fixed $h\in\{0,1,2\}$, define
\begin{equation*}
u_F(z)=\begin{cases}
z_1+F(w),                & h=0,\\
\frac{1}{4}(z_1+F(w))^2, & h=1,\\
e^{z_1}F(w),             & h=2,
\end{cases}
\end{equation*}
and define $u_G$ similarly.
Then, the following conditions are equivalent:
\begin{enumerate}
\item $u_F$ and $u_G$ are complex orthogonally affine equivalent.
\item $u_F$ and $u_G$ are affine equivalent.
\item There are $a,b,c,d\in\C$ with $a\neq0$ such that
\begin{equation}\label{Eq7}
G(w)=\begin{cases}
F(aw+b)+cw+d,          & h=0,\\
\epsilon F(aw+b)+cw+d, & h=1,\\
e^{cw+d}F(aw+b),       & h=2,
\end{cases}
\end{equation}
where $\epsilon\in\{-1,1\}$ when $h=1$.
\end{enumerate}

In addition, when $h=1$, the nonzero entire solutions not admitting entire square roots constitute exactly two affine equivalence classes, represented by $\frac{1}{4}(z_1^2+z_2^2)$ and $\frac{1}{4}(z_1^2+z_2^2+z_3^2)$.
So, given $h\in\{0,1,2\}$, affine equivalence and complex orthogonal affine equivalence coincide among all entire solutions of \eqref{Eq1}.
\end{theorem}

As a result of Theorems~\ref{Thm1.1} and \ref{Thm1.2}, one has a complete classification of nonconstant polynomial solutions of \eqref{Eq1}, up to affine equivalence, which, for $h=0$, refines the quadratic and cubic classifications of Nguyen--Armijo--Han \cite{NAH}.

\begin{corollary}\label{Cor1.3}
Let $u$ be a nonconstant polynomial solution of \eqref{Eq1}.
Set $w:=z_2+iz_3$.

\smallskip\noindent{\rm(I)} Suppose that $h=0$ and $\deg u=k$.
\begin{enumerate}
\item If $k=1$, then $u$ is complex orthogonally affine equivalent to $z_1$.
\item If $k=2,3$, then in suitable complex orthogonal affine coordinates,
\begin{equation}\label{Eq8}
u(z)=z_1+w^k.
\end{equation}
\item If $k\geq4$, then in suitable complex orthogonal affine coordinates,
\begin{equation*}
u(z)=z_1+\sum^{k-2}_{j=2}c_jw^j+w^k,\qquad c_j\in\C.
\end{equation*}
Two such solutions of the same degree $k$, with respective coefficients $c_j$ and $d_j$, are affine equivalent if and only if $d_j=\omega^jc_j$ for some nonzero $\omega\in\C$ with $\omega^k=1$ and every $j=2,\ldots,k-2$.
\end{enumerate}

\smallskip\noindent{\rm(II)} Suppose that $h=1$.
Then, $\deg u$ is even.
\begin{enumerate}
\item If $\deg u=2$, then in suitable complex orthogonal affine coordinates,
\begin{equation*}
u(z)=\frac{1}{4}\sum^r_{j=1}z^2_j,\qquad r\in\{1,2,3\},
\end{equation*}
and these solutions are pairwise affine inequivalent.
\item If $\deg u=2k\hspace{0.2mm},(k\geq2)$, then in suitable complex orthogonal affine coordinates,
\begin{equation*}
u(z)=\frac{1}{4}\biggl(z_1+\sum^{k-2}_{j=2}c_jw^j+w^k\biggr)^2,\qquad c_j\in\C,
\end{equation*}
where the sum is understood to be empty for $k=2,3$.
For $k\geq4$, two such solutions of the same degree $2k$, with respective coefficients $c_j$ and $d_j$, are affine equivalent if and only if $d_j=\omega^{j-k}c_j$ for some nonzero $\omega\in\C$ with $\omega^{2k}=1$ and every $ j=2,\ldots,k-2$.
\end{enumerate}

\smallskip\noindent{\rm(III)} When $h\geq2$, \eqref{Eq1} admits no nonconstant polynomial solutions.

Conversely, every polynomial of the above forms is a solution of the corresponding equation.
\end{corollary}

Corollary~\ref{Cor1.3} completely determines the ambiguity in the coefficients of the polynomial forms.
In Section~\ref{Sec5}, we further describe the corresponding equivalence classes via finite cyclic group actions and characterize, through the zero set of the Hessian, the polynomial solutions of \eqref{Eq1} for $h=0$ admitting the monomial form \eqref{Eq8}.

Our approach combines the method of characteristics with algebraic properties of Hessian matrices.
For related algebraic results on singular Hessians and polynomial quasi-translations, see de Bondt--van den Essen \cite{dBvE} and de Bondt \cite{dB}.
By the identity theorem, we can extend local characteristic identities along entire complex lines.
For $h=0,2$, these identities give $\rank(\Hess(u))\leq1$ and $\rank\bigl(J\bigl(\frac{\nabla u}{u}\bigr)\bigr)\leq1$, respectively, the latter holding provided $u\neq0$; a linear-algebraic analysis related to Abe's complex analogue of the Hartman--Nirenberg cylinder theorem \cite{kA} then gives rise to the desired representations.
For $h=1$, the characteristic identities provide an entire map $R(z):=z-2\nabla u(z)$ satisfying $R\circ R=R$, with all nonempty inverse images $R^{-1}(a)$ being affine subspaces of the same dimension.
This common dimension determines whether a nonzero solution admits an entire square root or takes the quadratic form \eqref{Eq4}.
Finally, restriction to suitable complex lines and explicit complex orthogonal affine changes of coordinates yield the equivalence criteria in Theorem~\ref{Thm1.2}, from which Corollary~\ref{Cor1.3} follows by polynomial normalization and coefficient comparison.

\section{Preliminaries and auxiliary lemmas}\label{Sec2}
We begin with a standard consequence of the method of characteristics for the complex eikonal equation; cf.~\cite[Lemma~2.2]{CC} for its real-variable counterpart.

\begin{lemma}\label{Lem2.1}
Let $\Omega\subseteq\C^n$ be open with $n\geq1$, and let $u$ be a holomorphic function on $\Omega$ such that $p^Tp=1$ with $p:=\nabla u$.
For all $a\in\Omega$ and sufficiently small $t\in\C$, we have $u(a+tp(a))=u(a)+t$ and $p(a+tp(a))=p(a)$.
When $\Omega=\C^n$, one has both identities for all $a\in\C^n$ and $t\in\C$.
\end{lemma}

\begin{proof}
Write $M:=\Hess(u)$.
Differentiating $p^Tp=1$ leads to $Mp=0$.
By the local existence theorem for holomorphic ODEs, there exists a local holomorphic solution $\gamma$ of $\gamma'(t)=p(\gamma(t))$ starting with $\gamma(0)=a$.
Since $\gamma''=(M\circ\gamma)\gamma'=(Mp)\circ\gamma=0$, we have $\gamma'(t)=p(\gamma(t))=p(\gamma(0))=p(a)$ and $\gamma(t)=a+tp(a)$.
Additionally, we have $(u\circ\gamma)'=(p\circ\gamma)^T\gamma'=(p^Tp)\circ\gamma=1$; thus, $u(\gamma(t))=u(\gamma(0))+t=u(a)+t$.
This proves both identities for all sufficiently small $t\in\C$.
If $\Omega=\C^n$, then both identities extend to all $t\in\C$ by the identity theorem.
\end{proof}

When $\Omega=\C^n$ and $u$ is a polynomial, the maps $z\mapsto z+t\nabla u(z)$ in Lemma~\ref{Lem2.1} are polynomial quasi-translations with inverses $z\mapsto z-t\nabla u(z)$; see de Bondt \cite{dB}.

\noindent\textbf{Admissible exponents $h$.}
Let $u\not\equiv0$ be an entire solution of $\sum^n_{j=1}u^2_{z_j}=u^h$ in $\C^n$ for an integer $h>2$.
Choose $a$ with $u(a)\neq0$ and fix a holomorphic logarithm of $u$ near $a$.
Use this logarithm to define the powers of $u$ and set $v(z):=\frac{2}{2-h}(u(z))^{\frac{2-h}{2}}$.
By differentiation, $\nabla v=u^{-\frac{h}{2}}\nabla u$ and $(\nabla v)^T\nabla v=u^{-h}(\nabla u)^T\nabla u=1$.
By Lemma~\ref{Lem2.1}, $v(a+tq(a))=v(a)+t$ holds for all sufficiently small $t\in\C$ with $q(a):=\nabla v(a)$.
Consequently,
\begin{equation*}
(v(a)+t)^2u(a+tq(a))^{h-2}=\frac{4}{(h-2)^2}.
\end{equation*}
As $h-2$ is a positive integer, both sides are entire functions of $t$, so that the equality holds for all $t\in\C$ by the identity theorem.
Taking $t=-v(a)$ gives a contradiction.
Thus, the existence of a nonzero entire solution requires that $h\leq2$.
Conversely, the representations \eqref{Eq2}, \eqref{Eq3}, and \eqref{Eq5} lead to nonconstant entire solutions for $h=0,1,2$, respectively.
This proves the admissibility assertion of Theorem~\ref{Thm1.1}.

\begin{lemma}\label{Lem2.2}
Let $\Omega\subseteq\C^n$ be open with $n\geq2$, and let $p:\Omega\to\C^n$ be a holomorphic map whose Jacobian $Jp=((p_j)_{z_k})^n_{j,k=1}$ is symmetric.
Suppose that $p^Tp=1$ and for each $z\in\Omega$, the complex line $z+\C p(z)$ is contained in $\Omega$ with $p(z+tp(z))=p(z)$ for all $t\in\C$.
Then, $(Jp)^{n-1}=0$ and $\rank(Jp)\leq n-2$ on $\Omega$.
\end{lemma}

\begin{proof}
Define the holomorphic map $\mathcal{F}_t:\Omega\to\Omega$ to be $\mathcal{F}_t(z):=z+tp(z)$ for $t\in\C$.
As $p(z+tp(z))=p(z)$ for all $z\in\Omega$ and $t\in\C$, we have
\begin{equation*}
\mathcal{F}_{-t}(\mathcal{F}_t(z))=z+tp(z)-tp(z+tp(z))=z,
\end{equation*}
and replacing $t$ by $-t$ again leads to $\mathcal{F}_t(\mathcal{F}_{-t}(z))=z$ on $\Omega$.
Thus, $\mathcal{F}_t$ is a holomorphic automorphism of $\Omega$ with inverse $\mathcal{F}_{-t}$.
By the chain rule, $J\mathcal{F}_{-t}(\mathcal{F}_t(z))J\mathcal{F}_t(z)=I_n$, so that $J\mathcal{F}_t(z)=I_n+tJp(z)$ is invertible at every $z\in\Omega$; thus, $\det(I_n+tJp(z))\neq0$ for all $z\in\Omega$ and $t\in\C$.
Fixing a $z\in\Omega$, $\det(I_n+tJp(z))$ is a polynomial in $t\in\C$ having constant term $1$, and hence, identically $1$, as it never vanishes.
Thus, the characteristic polynomial of $Jp$ is $\lambda^n$, so that $(Jp)^n=0$ by the Cayley--Hamilton theorem.

Differentiating $p^Tp=1$ and using the symmetry of $Jp$, we obtain $(Jp)p=0$.
As $p^Tp=1$ at each point of $\Omega$, one has the direct sum decomposition $\C^n=\C p\oplus p^\perp$ for $p^\perp:=\{w\in\C^n:p^Tw=0\}$.
For every $w\in p^\perp$, the symmetry of $Jp$ gives $p^T(Jp)w=((Jp)p)^Tw=0$.
So, $p^\perp$ is invariant under $Jp$, and $Jp|_{p^\perp}$ is an endomorphism of an $(n-1)$-dimensional space.
Since $Jp$ is nilpotent, all its eigenvalues are $0$.
Thus, the characteristic polynomial of $Jp|_{p^\perp}$ is $\lambda^{n-1}$, so that $(Jp|_{p^\perp})^{n-1}=0$ by the Cayley--Hamilton theorem.
In addition, $\rank(Jp|_{p^\perp})\leq n-2$.
Since $Jp$ vanishes on $\C p$, the direct sum decomposition yields $(Jp)^{n-1}=0$ and $\rank(Jp)\leq n-2$.
\end{proof}

The next lemma will be applied to both the gradients of entire functions and their logarithmic gradients away from their zeros.
When $\Omega=\C^n$, the conclusion of the lemma can also be deduced from Abe's complex analogue of the Hartman--Nirenberg cylinder theorem \cite[Proposition~4.1]{kA}.
Here, we give a direct proof using elementary arguments from complex analysis and linear algebra.

\begin{lemma}\label{Lem2.3}
Let $\Omega\subseteq\C^n$ be open with $n\geq2$, and let $p:\Omega\to\C^n$ be a holomorphic map with $(Jp)^T=Jp$ and $\rank(Jp)\leq1$ on $\Omega$.
Assume that if $p\equiv\eta$ for some $\eta\in\C^n$ on a nonempty relatively open subset $S$ of an affine hyperplane $\mathcal{P}$ with $S\subseteq\Omega$, then $\mathcal{P}\subseteq\Omega$ and $p\equiv\eta$ on $\mathcal{P}$.
If $Jp\not\equiv0$, then there are constant vectors $\sigma,\tau\in\C^n$, with $\tau\neq0$, and a nonempty open subset $U\subseteq\Omega$ such that $p(U)\subseteq\sigma+\C\tau$.
\end{lemma}

\begin{proof}
Choose $a\in\Omega$ with $\rank(Jp(a))=1$.
Then, one notes $\nabla p_j(a)\neq0$ for some $j\in\{1,2,\ldots,n\}$.
By the holomorphic inverse function theorem, we can take $s:=p_j$ as one of the local holomorphic coordinates near $a$.
Select a sufficiently small open neighborhood $U\subseteq\Omega$ of $a$ that is a polydisc in the local coordinates $(s,\xi_2,\ldots,\xi_n)$.
By the chain rule, the Jacobian of $p$ with respect to these local coordinates also has rank at most one.
Since $p_j=s$, the $j$-th row of this matrix is $(1,0,\ldots,0)$, and every other row is proportional to this row.
As a result, we have $\frac{\partial p_k}{\partial\xi_l}=0$ for all $1\leq k\leq n$ and $2\leq l\leq n$.
Thus, each $p_k$ depends only on $s$ in $U$, so that $p_k=\gamma_k(s)$ for some holomorphic function $\gamma_k$ on $s(U)$.
Define $\gamma:=(\gamma_1,\gamma_2,\ldots,\gamma_n)^T:s(U)\to\C^n$ to obtain $p=\gamma(s)$ on $U$.
Since $p_j=s$, we have $\gamma_j(t)=t$, and thus, $\gamma'_j(t)=1$ for all $t\in s(U)$.
In particular, $\gamma$ is injective and $\gamma'(t)\neq0$ throughout $s(U)$.

By the chain rule, $Jp=\gamma'(s)(\nabla s)^T$.
Since $(Jp)^T=Jp$, we have $\gamma'(s)(\nabla s)^T=(\nabla s)(\gamma'(s))^T$, so that $\gamma'_k(s)s_{z_l}=\gamma'_l(s)s_{z_k}$ for all $1\leq k,l\leq n$.
Take $k=j$ and use $\gamma'_j(s)=1$ to see $\nabla s=s_{z_j}\gamma'(s)$.
As $\nabla s\neq0$ on $U$, we have $s_{z_j}\neq0$ on $U$.

For each $t\in s(U)$, set $S_t:=\{z\in U:s(z)=t\}$.
By the choice of $U$, each $S_t$ is biholomorphic to an $(n-1)$-dimensional polydisc, and thus, is connected.
For every $z\in S_t$ and every tangent vector $v$ to $S_t$ at $z$, choose a local holomorphic curve $\alpha(\varsigma)$ in $S_t$ with $\alpha(0)=z$ and $\alpha'(0)=v$.
As $s(\alpha(\varsigma))\equiv t$, differentiation at $\varsigma=0$ yields $(\nabla s(z))^T\alpha'(0)=(\nabla s(z))^Tv=0$.
Noting that $\nabla s(z)=s_{z_j}(z)\gamma'(s(z))=s_{z_j}(z)\gamma'(t)$ on $S_t$ with $s_{z_j}\neq0$, we obtain $(\gamma'(t))^Tv=0$.

Define the linear function $L_t(z):=(\gamma'(t))^Tz$.
For every $z\in S_t$ and every tangent vector $v$ to $S_t$ at $z$, use the local holomorphic curve $\alpha$ above to see
\begin{equation*}
(L_t\circ\alpha)'(0)=(\gamma'(t))^T\alpha'(0)=(\gamma'(t))^Tv=0.
\end{equation*}
Thereby, every directional derivative of $L_t$ in a direction tangent to $S_t$ vanishes.
As $S_t$ is connected, $L_t$ is a constant on $S_t$; that is, one finds a constant $c_t\in\C$ such that $(\gamma'(t))^Tz=c_t$ for all $z\in S_t$.
Consequently, $S_t\subseteq\mathcal{P}_t:=\{z\in\C^n:(\gamma'(t))^Tz=c_t\}$.
Since $\gamma'(t)\neq0$, $\mathcal{P}_t$ is an affine hyperplane of complex dimension $n-1$.
Noting $S_t$ and $\mathcal{P}_t$ are of the same complex dimension, $S_t$ is relatively open in $\mathcal{P}_t$.
In addition, $S_t\neq\emptyset$ as $t\in s(U)$, and $S_t\subseteq U\subseteq\Omega$.
Since $p(z)=\gamma(s(z))=\gamma(t)$, a constant vector, on $S_t$, the hypothesis of the lemma leads to $\mathcal{P}_t\subseteq\Omega$ and $p\equiv\gamma(t)$ on $\mathcal{P}_t$.

Since $\gamma$ is injective and $p\equiv\gamma(t)$ on $\mathcal{P}_t$, one has $\mathcal{P}_{t_1}\cap\mathcal{P}_{t_2}=\emptyset$ provided $t_1\neq t_2$.
Since two nonparallel affine hyperplanes in $\C^n$ must intersect, all the hyperplanes $\mathcal{P}_t$ are parallel.
Fix $t_0\in s(U)$ and set $\tau:=\gamma'(t_0)\neq0$.
Then, $\gamma'(t)$ is proportional to $\tau$ for all $t\in s(U)$, so that $\gamma'(t)=\lambda_t\tau$ for some $\lambda_t\in\C$.
Compare the $j$-th components to see $\lambda_t=1$ by $\gamma'_j(t)=1=\gamma'_j(t_0)=\tau_j$.
So, $\gamma'(t)=\tau$ throughout $s(U)$.
As $s(U)$ is connected, a constant vector $\sigma\in\C^n$ exists such that $\gamma(t)=\sigma+t\tau$ for all $t\in s(U)$.
Thereby, $p(z)=\gamma(s(z))=\sigma+s(z)\tau$ on $U$, and hence $p(U)\subseteq\sigma+\C\tau$.
\end{proof}

\begin{lemma}\label{Lem2.4}
Let $G$ be an entire function on $\C^n$ such that $\nabla G(z)\in\C\tau$ for all $z\in\C^n$, where $\tau\in\C^n$ is a fixed nonzero vector.
Then, there exists an entire function $F$ on $\C$ such that $G(z)=F(\tau^Tz)$ for all $z\in\C^n$.
\end{lemma}

\begin{proof}
For every vector $v\in\C^n$ with $\tau^Tv=0$, the assumption $\nabla G(z)\in\C\tau$ leads to $(\nabla G(z))^Tv=0$ for all $z\in\C^n$.
Fix $z\in\C^n$.
Then, $\frac{d}{dt}G(z+tv)=(\nabla G(z+tv))^Tv=0$.
So, $G(z+tv)=G(z)$ for all $z\in\C^n$ and $t\in\C$ when $\tau^Tv=0$.

Since $\tau\neq0$, a vector $b\in\C^n$ with $\tau^Tb=1$ exists.
Define the entire function $F$ as $F(t):=G(tb)$ for $t\in\C$.
For each $z\in\C^n$, write $\tilde{z}:=(\tau^Tz)b$ and $v_z:=z-\tilde{z}$.
Then, $\tau^Tv_z=0$.
By the preceding observation, $G(\tilde{z}+tv_z)=G(\tilde{z})$ for all $t\in\C$.
Let $t=1$ and have $G(z)=G(\tilde{z}+v_z)=G(\tilde{z})=G((\tau^Tz)b)=F(\tau^Tz)$, as desired.
\end{proof}

\section{The cases \texorpdfstring{$h=0$}{h=0} and \texorpdfstring{$h=2$}{h=2}}\label{Sec3}

\subsection*{The eikonal equation}
Let $u$ be an entire function on $\C^3$ satisfying $(\nabla u)^T\nabla u=1$.
By Lemmas~\ref{Lem2.1} and \ref{Lem2.2}, we have $(\Hess(u))^2=0$ and $\rank(\Hess(u))\leq1$ on $\C^3$.

When $\Hess(u)\equiv0$, we get $u(z)=\sigma^Tz+c$ for some constant vector $\sigma\in\C^3$ and constant $c\in\C$.
Note $\sigma^T\sigma=1$.
Choose a complex orthogonal matrix $Q$ whose first column is $\sigma$, so that $Q^T\sigma=(1,0,0)^T$.
Under the change of coordinates $z=Qw$, we have $u(Qw)=w_1+c$, which is of the form \eqref{Eq2} with $F\equiv c$.

Now, suppose $\Hess(u)\not\equiv0$.
We apply Lemma~\ref{Lem2.3} to $p=\nabla u$ on $\Omega=\C^3$.
As $p$ is entire, the hypothesis of the lemma for affine hyperplanes is satisfied by the identity theorem.
So, there are constant vectors $\sigma,\tau\in\C^3$, with $\tau\neq0$, and a nonempty open subset $U\subseteq\C^3$ such that $p(z)\in\sigma+\C\tau$ for all $z\in U$.
By the identity theorem, this is true on $\C^3$.
Write $G(z):=u(z)-\sigma^Tz$ with $\nabla G(z)=p(z)-\sigma\in\C\tau$ for all $z\in\C^3$.
By Lemma~\ref{Lem2.4}, there is an entire function $F$ on $\C$ such that
\begin{equation}\label{Eq9}
u(z)=\sigma^Tz+F(\tau^Tz).
\end{equation}
Differentiating \eqref{Eq9} leads to $\nabla u(z)=\sigma+F'(\tau^Tz)\tau$.
Substitute this into $(\nabla u)^T\nabla u=1$ to see
\begin{equation*}
\sigma^T\sigma+2(\sigma^T\tau)F'(\tau^Tz)+(\tau^T\tau)(F'(\tau^Tz))^2=1.
\end{equation*}
Since $F'$ is nonconstant (otherwise, $u$ would be affine), one has $\sigma^T\sigma=1$, $\sigma^T\tau=0$, and $\tau^T\tau=0$, as stated in \eqref{Eq6}.
Conversely, under these conditions, direct calculations show that every function of the form \eqref{Eq9} satisfies $(\nabla u)^T\nabla u=1$.

Finally, we reduce \eqref{Eq9} to \eqref{Eq2} by a complex orthogonal change of coordinates.
As above, choose a complex orthogonal matrix $Q$ whose first column is $\sigma$.
Under the change of coordinates $z=Qw$, we have
\begin{equation*}
u(Qw)=(Q^T\sigma)^Tw+F((Q^T\tau)^Tw)=w_1+F((Q^T\tau)^Tw).
\end{equation*}
Write $\tilde{\tau}:=Q^T\tau=(\tilde{\tau}_1,\tilde{\tau}_2,\tilde{\tau}_3)^T$.
Recalling $Q^T\sigma=(1,0,0)^T$ and $QQ^T=I_3$, we have $\tilde{\tau}_1=(Q^T\sigma)^T(Q^T\tau)=\sigma^T\tau=0$.
Moreover, $\tilde{\tau}^T\tilde{\tau}=\tau^TQQ^T\tau=\tau^T\tau=0$, which gives $\tilde{\tau}_2^2+\tilde{\tau}_3^2=0$.
As $\tau\neq0$ and $Q^T$ is invertible, we have $\tilde{\tau}\neq0$, so that $\tilde{\tau}_2\neq0$.
It follows that $\tilde{\tau}_3=\pm i\tilde{\tau}_2$.
Write $b:=\tilde{\tau}_2\neq0$ to have $\tilde{\tau}=(0,b,\pm ib)^T$, and hence,
\begin{equation*}
u(Qw)=w_1+F(\tilde{\tau}^Tw)=w_1+F(b(w_2\pm iw_3)).
\end{equation*}
Changing the sign of $w_3$ if necessary and replacing $F(t)$ by $F(bt)$, it therefore gives the representation \eqref{Eq2}.
This proves Theorem~\ref{Thm1.1}(1).

\subsection*{The case \texorpdfstring{$h=2$}{h=2}}
Let $u\not\equiv0$ be an entire solution of $(\nabla u)^T\nabla u=u^2$ in $\C^3$.
On the nonempty open set $\Omega:=\{z\in\C^3:u(z)\neq0\}$, define $p:=\frac{\nabla u}{u}$, so that $p^Tp=1$ on $\Omega$.
For each $a\in\Omega$, let $v$ be a holomorphic logarithm of $u$ on a sufficiently small neighborhood $V_a$ of $a$.
As $\nabla v=p$ on $V_a$, $Jp=\Hess(v)$ is symmetric there.
Since $a\in\Omega$ is arbitrary, we have $(Jp)^T=Jp$ on $\Omega$.
Applying Lemma~\ref{Lem2.1} to $v$, we have $v(a+tp(a))=v(a)+t$ and $p(a+tp(a))=p(a)$ for all sufficiently small $t\in\C$.
Exponentiating the first identity gives $u(a+tp(a))=u(a)e^t$, which, upon multiplication by the second identity and by use of the definition of $p$, yields $\nabla u(a+tp(a))=\nabla u(a)e^t$.
As both sides of each identity (regarding $u$ and $\nabla u$) are entire functions of $t$, by the identity theorem, both identities hold for all $t\in\C$.
Since $u(a)e^t\neq0$ for all $t\in\C$, the first identity implies $a+\C p(a)\subseteq\Omega$, while the two identities together imply $p(a+tp(a))=p(a)$ for all $t\in\C$.
By Lemma~\ref{Lem2.2}, we have $(Jp)^2=0$ and $\rank(Jp)\leq1$ on $\Omega$.

When $Jp\equiv0$ on $\Omega$, there exists a constant vector $\sigma\in\C^3$ and a nonempty open subset of $\Omega$ on which $p\equiv\sigma$.
Then, $\sigma^T\sigma=1$.
As $u$ is entire, the identity theorem leads to $\nabla u=\sigma u$ on $\C^3$.
Thus, $\nabla(ue^{-\sigma^Tz})=e^{-\sigma^Tz}(\nabla u-\sigma u)\equiv0$ on $\C^3$, so that $u(z)=Ce^{\sigma^Tz}$ for some constant $C\neq0$.
As in the case of $h=0$, choose a complex orthogonal matrix $Q$ with first column $\sigma$.
Under the change of coordinates $z=Qw$, it yields that $u(Qw)=Ce^{w_1}$, which is of the form \eqref{Eq5} with $F\equiv C$.

Below, assume $Jp\not\equiv0$ on $\Omega$.
To apply Lemma~\ref{Lem2.3}, we first verify its hypothesis concerning affine hyperplanes.
Suppose that $p\equiv\eta$ for some $\eta\in\C^3$ on a nonempty relatively open subset $S$ of an affine hyperplane $\mathcal{P}$ with $S\subseteq\Omega$.
Then, $\nabla u=\eta u$ on $S$.
Again, since both sides of this identity are entire, the identity theorem applied to their restrictions to $\mathcal{P}$ yields $\nabla u=\eta u$ on $\mathcal{P}$.
As a result, $\nabla(ue^{-\eta^Tz})=e^{-\eta^Tz}(\nabla u-\eta u)=0$ at every point of $\mathcal{P}$.
Since $\mathcal{P}$ is connected, the function $u(z)e^{-\eta^Tz}$ is constant on $\mathcal{P}$.
Besides, this constant is nonzero since $u$ does not vanish on $S$.
It follows that $u$ does not vanish anywhere on $\mathcal{P}$, and therefore, $\mathcal{P}\subseteq\Omega$ and $p=\frac{\nabla u}{u}\equiv\eta$ on $\mathcal{P}$.
Thus, the hypothesis of Lemma~\ref{Lem2.3} regarding affine hyperplanes is satisfied.

By Lemma~\ref{Lem2.3}, there are constant vectors $\sigma,\tau\in\C^3$, with $\tau\neq0$, and a nonempty open subset $U\subseteq\Omega$ with $p(z)\in\sigma+\C\tau$ for all $z\in U$.
By restricting $U$ if necessary, we may assume that $U$ is connected.
Choose $j\in\{1,2,3\}$ with $\tau_j\neq0$ and define the holomorphic function $g(z):=\frac{1}{\tau_j}(p_j(z)-\sigma_j)$ on $U$.
Then, $p(z)=\sigma+g(z)\tau$ for all $z\in U$.
Note that $g$ is nonconstant. [Otherwise, $p\equiv\sigma+c\tau$ on $U$ for some constant $c\in\C$; by the identity theorem, we would have $\nabla u=(\sigma+c\tau)u$ throughout $\C^3$, and hence, $p\equiv\sigma+c\tau$ on $\Omega$, contradicting $Jp\not\equiv0$.]
Substitute $p=\sigma+g\tau$ into $p^Tp=1$ to see
\begin{equation*}
\sigma^T\sigma+2(\sigma^T\tau)g(z)+(\tau^T\tau)g^2(z)=1.
\end{equation*}
Comparison of coefficients gives $\sigma^T\sigma=1$, $\sigma^T\tau=0$, and $\tau^T\tau=0$, as stated in \eqref{Eq6}.

Now, define the entire function $\Phi(z):=u(z)e^{-\sigma^Tz}$ on $\C^3$.
On $U$, we have
\begin{equation*}
\nabla\Phi=e^{-\sigma^Tz}(\nabla u-\sigma u)=(p-\sigma)ue^{-\sigma^Tz}=g\Phi\tau.
\end{equation*}
As $\Phi_{z_j}=g\Phi\tau_j$ on $U$ and $\tau_j\neq0$, we have $g\Phi=\frac{1}{\tau_j}\Phi_{z_j}$, so that $\nabla\Phi=\frac{1}{\tau_j}\Phi_{z_j}\tau$ on $U$.
As both sides of the latter identity are entire, the identity holds throughout $\C^3$ by the identity theorem.
Thus, $\nabla\Phi(z)\in\C\tau$ for all $z\in\C^3$.
By Lemma~\ref{Lem2.4}, there exists an entire function $F$ on $\C$ such that $\Phi(z)=F(\tau^Tz)$.
Consequently,
\begin{equation}\label{Eq10}
u(z)=e^{\sigma^Tz}F(\tau^Tz),
\end{equation}
where $F\not\equiv0$ since $u\not\equiv0$, and $\sigma$ and $\tau$ satisfy \eqref{Eq6}.

Conversely, differentiating \eqref{Eq10} yields $\nabla u(z)=e^{\sigma^Tz}(F(\tau^Tz)\sigma+F'(\tau^Tz)\tau)$.
By \eqref{Eq6}, we note $(\nabla u)^T\nabla u=e^{2\sigma^Tz}F^2(\tau^Tz)=u^2$ on $\C^3$.

Finally, as \eqref{Eq9} and \eqref{Eq10} involve the same linear forms $\sigma^Tz$ and $\tau^Tz$, with $\sigma$ and $\tau$ satisfying \eqref{Eq6}, the analyses in the case $h=0$ apply here as well.
In particular, the same complex orthogonal change of coordinates $z=Qw$ gives
\begin{equation*}
u(Qw)=e^{w_1}F(b(w_2\pm iw_3)).
\end{equation*}
Changing the sign of $w_3$ if necessary and replacing $F(t)$ by $F(bt)$, it therefore gives the representation \eqref{Eq5}.
This proves Theorem~\ref{Thm1.1}(3).

\section{The case \texorpdfstring{$h=1$}{h=1}}\label{Sec4}
Throughout this section, write $p=\nabla u$ and $M=\Hess(u)$ for entire solutions $u$ of
\begin{equation}\label{Eq11}
p^Tp=u.
\end{equation}
We begin with a lemma that is valid in any dimension.

\begin{lemma}\label{Lem4.1}
Let $u$ be an entire solution of \eqref{Eq11} in $\C^n$.
Then, for all $z\in\C^n$ and $t\in\C$, we have
\begin{equation}\label{Eq12}
p(z+2tp(z))=(1+t)p(z).
\end{equation}
Define the entire map $R(z):=z-2p(z)$ and the set $T:=\{z\in\C^n:p(z)=0\}$.
Then, $R\circ R=R$ and $R(\C^n)=T$.
For each $a\in T$, we have $(2M(a))^2=2M(a)$ and
\begin{equation}\label{Eq13}
R^{-1}(a)=a+\operatorname{Im}M(a).
\end{equation}
Moreover, the matrix $P(z):=2M(R(z))$ satisfies
\begin{equation*}
P^T=P,\quad P^2=P,\quad PM=\frac{P}{2},\quad\rank P=r,\quad Pp=p
\end{equation*}
on $\C^n$ for some fixed integer $r$.
If $u\not\equiv0$, then $r\geq1$.
\end{lemma}

\begin{proof}
The case $u\equiv0$ is trivial.
So, suppose $u\not\equiv0$.
For each $z\in\C^n$ with $u(z)\neq0$, we choose a holomorphic square root of $u$ on a sufficiently small neighborhood of $z$ and set $v:=2\sqrt{u}$; differentiating $u=\frac{v^2}{4}$ gives $2p=v\nabla v$, which, together with \eqref{Eq11}, leads to $(\nabla v)^T\nabla v=1$ on this neighborhood.
Apply Lemma~\ref{Lem2.1} to $v$, with $s=tv(z)$, to see
\begin{equation*}
v(z+2tp(z))=v(z+tv(z)\nabla v(z))=v(z+s\nabla v(z))=v(z)+s=(1+t)v(z)
\end{equation*}
and $\nabla v(z+2tp(z))=\nabla v(z+s\nabla v(z))=\nabla v(z)$ for sufficiently small $t\in\C$.
Multiply these two identities and use $2p=v\nabla v$ again to obtain \eqref{Eq12} for all sufficiently small $t\in\C$.
As both sides of \eqref{Eq12} are entire functions of $t$, the identity holds for all $t\in\C$ by the identity theorem.
As this holds for every $z$ with $u(z)\neq0$, another application of the identity theorem yields \eqref{Eq12} for all $z\in\C^n$ and $t\in\C$.

Taking $t=-1$ in \eqref{Eq12} leads to $p(R(z))=0$ for each $z\in\C^n$, so that $R(\C^n)\subseteq T$.
Conversely, for all $a\in T$, one has $R(a)=a$, so that $T\subseteq R(\C^n)$.
Thus, $R(\C^n)=T$.
Moreover, $R(R(z))=R(z)-2p(R(z))=R(z)$ for all $z\in\C^n$, yielding $R\circ R=R$.
Differentiating $p\circ R=0$ leads to $M(R(z))(I_n-2M(z))=0$.
For every $a\in T$, as $R(a)=a$, we have $M(a)(I_n-2M(a))=0$, or equivalently, $(2M(a))^2=2M(a)$.
Moreover, $P(I_n-2M)=0$ by the definition of $P$, so that $PM=\frac{P}{2}$.

By \eqref{Eq12}, we also have
\begin{equation}\label{Eq14}
R(z+2tp(z))=z+2tp(z)-2(1+t)p(z)=R(z)
\end{equation}
for all $t\in\C$ and $z\in\C^n$.
For each $a\in T$, take any $z\in R^{-1}(a)$ to see $z-2p(z)=a$.
Differentiating \eqref{Eq12} with respect to $t$ and letting $t=-1$ leads to $2M(a)p(z)=p(z)$.
Hence, $z-a=2p(z)=4M(a)p(z)\in\operatorname{Im}M(a)$, or equivalently, $z\in a+\operatorname{Im}M(a)$.
Since $z\in R^{-1}(a)$ is arbitrary, we arrive at $R^{-1}(a)\subseteq a+\operatorname{Im}M(a)$.

Conversely, fix $a\in T$ and $w\in\C^n$.
Applying \eqref{Eq14} with $z=a+\varepsilon w$ and $2t=\frac{1}{\varepsilon}$ for arbitrary $\varepsilon\in\C\setminus\{0\}$, we obtain $R\bigl(a+\varepsilon w+\frac{p(a+\varepsilon w)}{\varepsilon}\bigr)=R(a+\varepsilon w)$.
Since $p(a)=0$ and $Jp(a)=M(a)$, it follows that $\lim_{\varepsilon\to0}\frac{p(a+\varepsilon w)}{\varepsilon}=M(a)w$.
By the continuity of $R$, letting $\varepsilon\to0$ in the above identity involving $R$ gives $R(a+M(a)w)=R(a)=a$; so, $a+M(a)w\in R^{-1}(a)$.
As $w\in\C^n$ is arbitrary, we have $a+\operatorname{Im}M(a)\subseteq R^{-1}(a)$.
Alongside the reverse inclusion established above, this proves \eqref{Eq13}.

Finally, noticing $R(\C^n)=T$, one has $P^T=P$ and $P^2=P$ by the definition of $P$.
So, for any $z\in\C^n$, the minimal polynomial of $P(z)$ divides $\lambda(\lambda-1)$.
As $\lambda(\lambda-1)$ has no multiple roots, $P(z)$ is diagonalizable with eigenvalues equaling to $0$ or $1$, so that $\rank P(z)=\tr P(z)$.
As $\tr P(z)$ is an integer-valued continuous function on $\C^n$, it is constant, say, $r$.
Since $2M(a)p(z)=p(z)$ when $R(z)=a$, we see $P(z)p(z)=$ $2M(R(z))p(z)=p(z)$ for all $z\in\C^n$.
If $r=0$, then $P\equiv0$, so that $p=Pp\equiv0$, and thus, $u=p^Tp\equiv0$ in view of \eqref{Eq11}.
Therefore, if $u\not\equiv0$, then $r\geq1$.
\end{proof}

\begin{lemma}\label{Lem4.2}
Assume that $P$ is an $n\times n$ complex matrix with $P^T=P$ and $P^2=P$.
Let $V:=\operatorname{Im}P$.
Then, $\ker P=V^\perp$ and $V\oplus V^\perp=\C^n$, where orthogonality is taken with respect to the bilinear form $x^Ty$.
Moreover, $Pv=v$ for all $v\in V$ and $Pw=0$ for all $w\in V^\perp$.
In particular, $P$ is uniquely determined by its image.
\end{lemma}

\begin{proof}
Since $P^T=P$, we see $x^T(Py)=(Px)^Ty$ for all $x,y\in\C^n$.
By the definition of $V^\perp$ and the nondegeneracy of the bilinear form $x^Ty$, we have
\begin{equation*}
x\in V^\perp\iff x^T(Py)=(Px)^Ty=0\hspace{2mm}\forall y\in\C^n\iff Px=0.
\end{equation*}
Thus, $\ker P=V^\perp$.

Since $P^2=P$, we have $P(I_n-P)=0$.
For all $x\in\C^n$, write $x=Px+(I_n-P)x$, where $Px\in V$ and $(I_n-P)x\in\ker P=V^\perp$, to observe $V+V^\perp=\C^n$.
Moreover, for every $v\in V$, there exists $y\in\C^n$ such that $v=Py$, and thus, $Pv=P^2y=Py=v$.
On the other hand, $Pw=0$ for all $w\in V^\perp=\ker P$.
So, for every $x\in V\cap V^\perp$, we have $x=Px=0$, yielding $V\cap V^\perp=\{0\}$.
Hence, $V\oplus V^\perp=\C^n$.

Finally, for every $x\in\C^n$, let $x=v+w$ be its unique decomposition with $v\in V$ and $w\in V^\perp$.
Then, $Px=Pv+Pw=v$.
Since $v$ is uniquely determined by $x$ and $V$, the action of $P$ on every $x\in\C^n$ is completely determined by $V$.
So, $P$ is uniquely determined by its image.
\end{proof}

We now finish the proof of Theorem~\ref{Thm1.1}(2).
Let $u\not\equiv0$ be an entire solution of \eqref{Eq11} in $\C^3$.
By Lemma~\ref{Lem4.1}, the constant rank $r$ of $P$ belongs to $\{1,2,3\}$.
We distinguish the following two cases.

\medskip\noindent\textbf{Case $r=1$.}
We observe that the condition $\rank P=1$ ensures the existence of local holomorphic square roots of $u$ everywhere on $\C^3$, including even at its zeros, thereby enabling us to reduce this case to that of $h=0$.
Fix $b\in\C^3$.
As $\tr P(b)=1$, we have $P_{jj}(b)\neq0$ for some $j=1,2,3$.
Choose a sufficiently small open neighborhood $V_b$ of $b$ on which $P_{jj}\neq0$.
As $\rank P=1$ and $Pe_j\neq0$ on $V_b$, we know $\operatorname{Im}P=\C Pe_j$ there, where $e_j$ denotes the $j$-th coordinate vector.
Noting $p=Pp\in\operatorname{Im}P$, we have $p(z)=c_zP(z)e_j$ for some $c_z\in\C$ at each $z\in V_b$.
Comparing the $j$-th components leads to $p_j(z)=c_zP_{jj}(z)$, so that $c_z=\frac{p_j(z)}{P_{jj}(z)}$.
Thus, $p=\frac{p_j}{P_{jj}}Pe_j$ on $V_b$.
Recalling $P^TP=P^2=P$, by \eqref{Eq11}, we have
\begin{equation*}
u=p^Tp=\frac{p^2_j}{P^2_{jj}}e^T_jP^TPe_j=\frac{p^2_j}{P^2_{jj}}e^T_jPe_j=\frac{p^2_j}{P_{jj}}.
\end{equation*}
Since $P_{jj}$ is holomorphic and nonvanishing on $V_b$, by shrinking $V_b$ if necessary, we obtain a holomorphic square root of $u$ on $V_b$ defined as $\frac{p_j}{\sqrt{P_{jj}}}$.

Since $b\in\C^3$ is arbitrary, $u$ admits local holomorphic square roots everywhere on $\C^3$.
In particular, the above construction remains true at every zero $z_0$ of $u$, since we still have $\tr P(z_0)=1$, guaranteing $P_{j_0j_0}(z_0)\neq0$ for some $j_0\in\{1,2,3\}$.
As any two local holomorphic square roots of $u$ may differ at most by a sign on each connected component of their common domain, a local holomorphic square root of $u$ can indeed be analytically continued along every path in $\C^3$.
By the simple connectedness of $\C^3$ and the monodromy theorem (cf.~Narasimhan~\cite[Chapter~2, Theorem~3]{rN}), there is an entire function $f$ on $\C^3$ such that $f^2=u$.

Set $v:=2f$, so that $u=\frac{v^2}{4}$ and $2p=v\nabla v$.
Substituting these identities into \eqref{Eq11} yields $v^2((\nabla v)^T\nabla v-1)=0$ on $\C^3$.
As $v\not\equiv0$, we have $(\nabla v)^T\nabla v=1$ throughout $\C^3$ by the identity theorem.
Applying the classification established in the case $h=0$ to $v$, we obtain $v(Qw)=w_1+F(w_2+iw_3)$ for some complex orthogonal matrix $Q$ and entire function $F$ on $\C$.
Consequently,
\begin{equation*}
u(Qw)=\frac{1}{4}v^2(Qw)=\frac{1}{4}(w_1+F(w_2+iw_3))^2,
\end{equation*}
which leads to the representation \eqref{Eq3}.

\medskip\noindent\textbf{Case $r\geq2$.}
By \eqref{Eq13}, for each $a\in T$, the inverse image $R^{-1}(a)$ is an affine subspace of dimension $r$.
If $r=2$, the inverse images $R^{-1}(a)=a+\operatorname{Im}M(a)$, as $a$ ranges over $T$, are pairwise disjoint affine planes in $\C^3$, since $R^{-1}(a)\cap R^{-1}(b)=\emptyset$ when $a\neq b$.
Suppose that $\operatorname{Im}M(a)\neq\operatorname{Im}M(b)$ for some $a,b\in T$.
As both are two-dimensional linear subspaces of $\C^3$, $\operatorname{Im}M(a)+\operatorname{Im}M(b)=\C^3$ holds.
In particular, we can write $b-a=v-w$ for some $v\in\operatorname{Im}M(a)$ and $w\in\operatorname{Im}M(b)$, so that $a+v=b+w$ lies in both $R^{-1}(a)$ and $R^{-1}(b)$, contradicting their disjointness.
So, $\operatorname{Im}M(a)=\operatorname{Im}M(b)$ for all $a,b\in T$.
If $r=3$, we have $\operatorname{Im}M(a)=\C^3$ for all $a\in T$, and thus, each inverse image $R^{-1}(a)$ is the whole of $\C^3$, which, from the disjointness of the inverse images of distinct points, implies that $T$ consists of a single point.
In either case, the linear subspace $V:=\operatorname{Im}M(a)$ is independent of the choice of $a\in T$.

Recalling $P(z)=2M(R(z))$ and $R(\C^3)=T$, we have $\operatorname{Im}P(z)=V$ for all $z\in\C^3$.
As $P^T=P$ and $P^2=P$, it follows from Lemma~\ref{Lem4.2} that $P(z)$ is uniquely determined by $V$.
As $V$ is independent of $z$, the matrix $P$ is constant.
Differentiating $Pp=p$ says $PM=M$, which, by $PM=\frac{P}{2}$ in Lemma~\ref{Lem4.1}, leads to $M=\frac{P}{2}$.

Fix $a\in T$.
Then, $p(a)=0$.
So, integrate $Jp=M=\frac{P}{2}$ to note $p(z)=\frac{1}{2}P(z-a)$ for all $z\in\C^3$.
As $P^TP=P^2=P$, we have by \eqref{Eq11}
\begin{equation*}
u(z)=p(z)^Tp(z)=\frac{1}{4}(z-a)^TP^TP(z-a)=\frac{1}{4}(z-a)^TP(z-a).
\end{equation*}
Recall $\ker P=V^\perp$ and $V\oplus V^\perp=\C^3$ by Lemma~\ref{Lem4.2}.
Choose a complex orthogonal matrix $Q$ whose first $r$ columns form an orthonormal basis of $V$ while the remaining columns form an orthonormal basis of $V^\perp$.
As $Pv=v$ for all $v\in V$ and $Pw=0$ for all $w\in V^\perp$, we have $Q^TPQ=\operatorname{diag}(I_r,0_{3-r})$.
Under the complex orthogonal affine change of coordinates $z=a+Qw$, we obtain
\begin{equation*}
u(a+Qw)=\frac{1}{4}w^TQ^TPQw=\frac{1}{4}\sum^r_{j=1}w^2_j,
\end{equation*}
which gives the representation \eqref{Eq4}.

Conversely, a direct computation implies that every function of the form \eqref{Eq3} or \eqref{Eq4} satisfies \eqref{Eq11}.
In addition, every function of the form \eqref{Eq3} admits an entire square root, whereas each polynomial in \eqref{Eq4} has a simple zero at $(1,i,0)$.
Since the gradient of the square of an entire function vanishes at each zero of that function, neither polynomial in \eqref{Eq4} admits an entire square root.
This proves Theorem~\ref{Thm1.1}(2).

\section{Affine equivalence, polynomial solutions, and examples}\label{Sec5}
\begin{proof}[Proof of Theorem~\ref{Thm1.2}]
The implication ${\rm(1)}\Rightarrow{\rm(2)}$ is immediate by definition.

We next prove ${\rm(2)}\Rightarrow{\rm(3)}$.
Assume that $u_G=u_F\circ\mathcal{T}$ for a complex affine map $\mathcal{T}(z)=Az+\beta$, with $A\in GL_3(\C)$ and $\beta\in\C^3$.
Let $\tau:=(0,1,i)^T$.
As $z\mapsto\tau^Tz$ and $z\mapsto\tau^TAz$ are linear forms, their kernels $V_1$ and $V_2$ are two-dimensional subspaces of $\C^3$.
Clearly, $V_1\cup V_2\neq\C^3$ if $V_1=V_2$, while otherwise $x+y\notin V_1\cup V_2$ for any $x\in V_1\setminus V_2$ and $y\in V_2\setminus V_1$.
Select a vector outside $V_1\cup V_2$ and rescale it to have $v\in\C^3$ such that $\tau^Tv=1$ and $\tau^TAv\neq0$.
Set $a:=\tau^TAv$ and $b:=\tau^T\beta$.

When $h=0$ or $h=1$, write $\varpi(z):=z_1+F(\tau^Tz)$ and $\widehat{\varpi}(z):=z_1+G(\tau^Tz)$.
The assumed identity $u_G=u_F\circ\mathcal{T}$ says $\widehat{\varpi}=\varpi\circ\mathcal{T}$ if $h=0$ and $\widehat{\varpi}=\epsilon\varpi\circ\mathcal{T}$ for some constant $\epsilon\in\{-1,1\}$ by the identity theorem if $h=1$.
Thus, in both cases, with $\epsilon=1$ if $h=0$, we have $z_1+G(\tau^Tz)=\epsilon((Az+\beta)_1+F(\tau^T(Az+\beta)))$.
Restrict this identity to the complex line $z=sv$ for $s\in\C$.
Note $w=z_2+iz_3=\tau^Tz=s\tau^Tv=s$ along this line and $\mathcal{T}(sv)=sAv+\beta$.
Thus, one has $sv_1+G(s)=\epsilon(s(Av)_1+\beta_1+F(as+b))$.
As $s$ ranges over $\C$, this leads to $G(w)=\epsilon F(aw+b)+cw+d$ for all $w\in\C$, where $c:=\epsilon(Av)_1-v_1$ and $d:=\epsilon\beta_1$.

When $h=2$, restricting the identity $u_G=u_F\circ\mathcal{T}$ to the same complex line gives $e^{sv_1}G(s)=e^{s(Av)_1+\beta_1}F(as+b)$.
Thus, $G(w)=e^{cw+d}F(aw+b)$ for all $w\in\C$ with $c:=(Av)_1-v_1$ and $d:=\beta_1$.
This proves \eqref{Eq7} in all three cases.

We next prove ${\rm(3)}\Rightarrow{\rm(1)}$ simultaneously for all three cases.
For the constants in \eqref{Eq7}, consider the affine change of coordinates $\xi=Qz+\delta$, where
\begin{equation*}
Q=\begin{pmatrix}
\epsilon      & \epsilon c             & i\epsilon c\\
-\frac{c}{a}  & \frac{a^2+1-c^2}{2a}   & i\frac{a^2-1-c^2}{2a}\smallskip\\
-i\frac{c}{a} & -i\frac{a^2-1+c^2}{2a} & \frac{a^2+1+c^2}{2a}
\end{pmatrix},\qquad\delta=\begin{pmatrix}
\epsilon d\\
\frac{b}{2}\smallskip\\
-i\frac{b}{2}
\end{pmatrix},
\end{equation*}
with $\epsilon=1$ if $h=0$ or $h=2$.
Noting $\epsilon^2=1$ and $w=z_2+iz_3$, we have
\begin{equation*}
\begin{split}
&z^TQ^TQz=(\xi-\delta)^T(\xi-\delta)=(\xi_1-\epsilon d)^2+\Bigl(\xi_2-\frac{b}{2}\Bigr)^2+\Bigl(\xi_3+i\frac{b}{2}\Bigr)^2\\
=\,&(\xi_1-\epsilon d)^2+(\xi_2+i\xi_3-b)(\xi_2-i\xi_3)\\
=\,&(z_1+c(z_2+iz_3))^2+(z_2+iz_3)(z_2-iz_3-2cz_1-c^2(z_2+iz_3))\\
=\,&(z_1+cw)^2+w(z_2-iz_3-2cz_1-c^2w)=z^2_1+z^2_2+z^2_3=z^Tz.
\end{split}
\end{equation*}
As $Q^TQ-I_3$ is symmetric, it yields that $Q^TQ=I_3$.
Thus, the change of coordinates $z\mapsto\xi=Qz+\delta$ is complex orthogonal affine.

In these coordinates, for $h=0$ or $h=1$, it follows from \eqref{Eq7} that
\begin{equation*}
\xi_1+F(\xi_2+i\xi_3)=\epsilon(z_1+cw+d)+F(aw+b)=\epsilon(z_1+G(w)).
\end{equation*}
For $h=2$, we similarly have
\begin{equation*}
e^{\xi_1}F(\xi_2+i\xi_3)=e^{z_1+cw+d}F(aw+b)=e^{z_1}G(w).
\end{equation*}
Consequently, $u_F(\xi)=u_G(z)$ in all three cases, establishing ${\rm(3)}\Rightarrow{\rm(1)}$, and hence, the equivalence of all the three situations.

When $h=1$, by Theorem~\ref{Thm1.1}(2), every nonzero entire solution not admitting an entire square root is complex orthogonally affine equivalent to one of the quadratic forms $u_r(z)=\frac{1}{4}\sum^r_{j=1}z^2_j$ in \eqref{Eq4}, with $r\in\{2,3\}$.
Noticing the rank of the Hessian is invariant under invertible affine changes of coordinates and $\rank(\Hess(u_r)=r)$, the two quadratic forms are affine inequivalent.
Moreover, neither is affine equivalent to a solution of the form \eqref{Eq3}, in view that the existence of an entire square root is also an affine invariant.

By Theorem~\ref{Thm1.1}, the representations exhaust all the nonconstant entire solutions of \eqref{Eq1}.
Noting the zero solution, when applicable, constitutes a separate equivalence class, affine equivalence and complex orthogonal affine equivalence coincide among all the entire solutions of \eqref{Eq1} for each fixed $h\in\{0,1,2\}$.
\end{proof}

\begin{proof}[Proof of Corollary~\ref{Cor1.3}]
By Theorem~\ref{Thm1.1}, in suitable complex orthogonal affine coordinates, every nonconstant polynomial solution is of the form $u(z)=z_1+F(w)$ for $h=0$, and either of the form $u(z)=\frac{1}{4}(z_1+F(w))^2$ or one of the quadratic forms in \eqref{Eq4} for $h=1$, where $w=z_2+iz_3$ and $F$ is a polynomial.

When $F$ is affine, Theorem~\ref{Thm1.2} yields affine equivalence to $z_1$ if $h=0$ and to $\frac{1}{4}z^2_1$ if $h=1$, and the three quadratic forms $\frac{1}{4}\sum^r_{j=1}z^2_j$ for $r\in\{1,2,3\}$ are pairwise affine inequivalent, since their Hessians have distinct ranks.

We may thus suppose that $F$ is a polynomial of degree $k\geq2$, so that the corresponding solutions have degrees $k$ and $2k$ for $h=0$ and $h=1$, respectively.
Write $F(w)=\sum^k_{j=0}a_jw^j$ with $a_k\neq0$, and select $a,b\in\C$ with $a_ka^k=1$ and $b=-\frac{a_{k-1}}{ka_k}$.
Then, $F(aw+b)$ is monic with vanishing coefficient of $w^{k-1}$.
Set $c=-aF'(b)$ and $d=-F(b)$ to observe $G(w):=F(aw+b)+cw+d=w^k+\sum^{k-2}_{j=2}c_jw^j$.
By Theorem~\ref{Thm1.2}, with $\epsilon=1$ when $h=1$, this leads to the asserted polynomial solution forms for both cases.
In particular, the sum is empty for $k=2,3$.

To determine the ambiguity in the coefficients of these solutions, let $k\geq4$ and consider $F(w)=w^k+\sum^{k-2}_{j=2}c_jw^j$ and $G(w)=w^k+\sum^{k-2}_{j=2}d_jw^j$.
By Theorem~\ref{Thm1.2}, the corresponding solutions are affine equivalent if and only if for some $a,b,c,d\in\C$ with $a\neq0$, $G(w)=\epsilon F(aw+b)+cw+d$, where $\epsilon=1$ if $h=0$ and $\epsilon\in\{-1,1\}$ if $h=1$.
Comparing the coefficients of $w^k$ and $w^{k-1}$ gives $\epsilon a^k=1$ and $\epsilon ka^{k-1}b=0$, respectively, so that $b=0$.
Comparison of the constant and linear coefficients gives $c=d=0$, and the remaining coefficients satisfy $d_j=\epsilon a^jc_j$ for $j=2,\ldots,k-2$.
For $h=0$, these relations lead to $a^k=1$ and $d_j=a^jc_j$.
For $h=1$, since $\epsilon=a^{-k}$ and $\epsilon^2=1$, they are equivalent to $a^{2k}=1$ and $d_j=a^{j-k}c_j$.
Conversely, either set of relations yields the required functional identity with $b=c=d=0$, and thus, affine equivalence by Theorem~\ref{Thm1.2}.

Finally, the nonexistence of nonconstant polynomial solutions for $h\geq2$ holds in any dimensions, as follows from a straightforward degree comparison.

Conversely, by Theorem~\ref{Thm1.1}, every polynomial of the asserted forms is a solution of \eqref{Eq1} for the corresponding value of $h\in\{0,1\}$.
\end{proof}

\begin{remark}\label{Rem5.1}
Let $\mu_m:=\{\omega\in\C:\omega^m=1\}$ be the multiplicative group of the $m$-th roots of unity for some positive integer $m$.
For each $k\geq4$, Corollary~\ref{Cor1.3} shows that the equivalence classes of polynomial solutions of degree $k$ for $h=0$ and degree $2k$ for $h=1$ are parametrized by the orbit spaces $\C^{k-3}/\mu_k$ and $\C^{k-3}/\mu_{2k}$, respectively, under the following group actions:
\begin{equation*}
\begin{split}
&\omega\cdot(c_2,\ldots,c_{k-2})=(\omega^2c_2,\ldots,\omega^{k-2}c_{k-2}),\qquad\omega\in\mu_k,\\
&\omega\cdot(c_2,\ldots,c_{k-2})=(\omega^{2-k}c_2,\ldots,\omega^{-2}c_{k-2}),\qquad\omega\in\mu_{2k},
\end{split}
\end{equation*}
for $h=0$ and $h=1$, respectively.
Since $\mu_k$ and $\mu_{2k}$ are finite and $\C^{k-3}$ is uncountable for $k\geq4$, both orbit spaces are uncountable.
Therefore, for $h=0$, there exists exactly one equivalence class in each of degrees one, two, and three, and there are uncountably many equivalence classes in every degree $k\geq4$, whereas for $h=1$, there are exactly three equivalence classes in degree two, exactly one in each of degrees four and six, and uncountably many in every even degree greater than or equal to eight.

For instance, two quartic solutions $z_1+w^4+cw^2$ and $z_1+w^4+dw^2$ for $h=0$ are affine equivalent if and only if $d=\omega^2c$ for some $\omega\in\mu_4$, or equivalently, $d^2=c^2$; their associated degree-eight solutions $\frac{1}{4}(z_1+w^4+cw^2)^2$ and $\frac{1}{4}(z_1+w^4+dw^2)^2$ for $h=1$ are affine equivalent if and only if $d=\omega^{-2}c$ for some $\omega\in\mu_8$, or equivalently, $d^4=c^4$.
Thus, the equivalence classes in these two cases are completely determined by the invariants $c^2$ and $c^4$, respectively.
In either case, every solution corresponding to $c\neq0$ is affine  inequivalent to the one corresponding to $c=0$.
Moreover, for every $c\neq0$, the quartic solutions associated with $c$ and $ic$ are affine inequivalent, whereas their squares are affine equivalent.
\end{remark}

\begin{remark}\label{Rem5.2}
Let $u(z)=z_1+F(w)$, where $F$ is a polynomial of degree $k\geq3$.
By the equivalence criterion \eqref{Eq7} in Theorem~\ref{Thm1.2}, $u$ admits the monomial form \eqref{Eq8} under an invertible complex affine change of coordinates if and only if for some $a,b,c,d\in\C$ with $a\neq0$, $F(w)=(aw+b)^k+cw+d$, which is equivalent to $F''$ having only one distinct zero, as can be showed by differentiating twice, or conversely, by integrating $F''(w)=A(w-\alpha)^{k-2}$ twice, where $A,\alpha\in\C$ with $A\neq0$.

Moreover, recalling $w=z_2+iz_3$ and setting $\tau=(0,1,i)^T$, since
\begin{equation*}
\Hess(u)(z)=\begin{pmatrix}
0 & 0       & 0\\
0 & F''(w)  & iF''(w)\\
0 & iF''(w) & -F''(w)
\end{pmatrix}=F''(w)\tau\tau^T,
\end{equation*}
the zero set of $\Hess(u)$ consists of the pairwise disjoint parallel affine hyperplanes $\{z\in\C^3:z_2+iz_3=\alpha\}$ when $\alpha$ spans over the distinct zeros of $F''$.
Consequently, $u$ admits the form \eqref{Eq8} if and only if the zero set of $\Hess(u)$ is a single affine hyperplane.
Note here that the number of irreducible components of this zero set is invariant under invertible complex affine changes of coordinates as $\Hess(u\circ T)=A^T(\Hess(u)\circ T)A$ for any affine map $T(z)=Az+b$ with $A\in GL_3(\C)$.

So, for each $k\geq4$, the solution $u_k(z)=z_1+w^k+w^2$ cannot admit the monomial form \eqref{Eq8}, since $k(k-1)w^{k-2}+2$ has exactly $k-2$ distinct zeros, and thus, the zero set of $\Hess(u_k)$ consists of $k-2$ distinct affine hyperplanes.

For $h=1$, the corresponding solution $\frac{1}{4}u^2$ is affine equivalent to $\frac{1}{4}(z_1+w^k)^2$ if and only if $u$ admits the form \eqref{Eq8}, since the factor $\epsilon\in\{-1,1\}$ in \eqref{Eq7} can be absorbed into the coefficients $a$ and $b$ of $(aw+b)^k$.
Particularly, for each $k\geq4$, the solutions $\frac{1}{4}(z_1+w^k+w^2)^2$ and $\frac{1}{4}(z_1+w^k)^2$ are affine inequivalent.
\end{remark}

\begin{example}\label{Exm5.3}
Let $\sigma=\frac{1}{5}(3,-4,0)^T$ and $\tau=(4,3,i5)^T$, which satisfy \eqref{Eq6}.
For every nonaffine entire $F$ on $\C$, the solution $u(z)=\sigma^Tz+F(\tau^Tz)$ of the normalized eikonal equation satisfies $u_{z_j}=\sigma_j+\tau_jF'(\tau^Tz)$ for each $j$.
As $F'$ is nonconstant and $\tau_j\neq0$, none of $u_{z_j}$ is constant for $j=1,2,3$; see also Li \cite{bqL1}.
This illustrates the necessity of allowing complex orthogonal changes of coordinates rather than merely permutations of coordinates in obtaining the representation \eqref{Eq2}.
\end{example}

\begin{example}\label{Exm5.4}
Let $e=(1,1,1)^T$ and $P=I_3-\frac{1}{3}ee^T$.
Since $e^Te=3$, we have $P^T=P$, $P^2=P$, and $\ker P=\C e$, so that $\rank P=2$.
Thus, the function
\begin{equation*}
u(z)=\frac{1}{4}z^TPz=\frac{1}{6}(z^2_1+z^2_2+z^2_3-z_1z_2-z_1z_3-z_2z_3)
\end{equation*}
is a solution of \eqref{Eq11}, as $\nabla u=\frac{1}{2}Pz$ and $(\nabla u)^T\nabla u=\frac{1}{4}z^TP^2z=u$.
Choose the complex orthogonal change of coordinates $\xi=Qz$, where, for convenience of calculation,
\begin{equation*}
P=\frac{1}{3}\begin{pmatrix}
2  & -1 & -1\\
-1 & 2  & -1\\
-1 & -1 & 2
\end{pmatrix},\qquad Q=\begin{pmatrix}
\frac{1}{\sqrt{2}} & -\frac{1}{\sqrt{2}} & 0\smallskip\\
\frac{1}{\sqrt{6}} & \frac{1}{\sqrt{6}}  & -\frac{2}{\sqrt{6}}\smallskip\\
\frac{1}{\sqrt{3}} & \frac{1}{\sqrt{3}}  & \frac{1}{\sqrt{3}}
\end{pmatrix}.
\end{equation*}
Then, $QQ^T=I_3$ and $QPQ^T=\operatorname{diag}(1,1,0)$; therefore, we have
\begin{equation*}
u=\frac{1}{4}z^TPz=\frac{1}{4}\xi^TQPQ^T\xi=\frac{1}{4}(\xi^2_1+\xi^2_2),
\end{equation*}
as asserted by Theorem~\ref{Thm1.1}$(2)$.
By Corollary~\ref{Cor1.3}, $u$ is affine inequivalent to either of the other two quadratic solution forms $\frac{1}{4}\xi^2_1$ and $\frac{1}{4}(\xi^2_1+\xi^2_2+\xi^2_3)$.
\end{example}

\begin{example}\label{Exm5.5}
To show the dimensional restriction of Theorem~\ref{Thm1.1}, take
\begin{equation*}
u(z)=z_1\cos(z_3+iz_4)+z_2\sin(z_3+iz_4).
\end{equation*}
Then, we have $\sum^4_{j=1}u^2_{z_j}=1$.
However, for
\begin{equation*}
M:=\Hess(u)(0)=\begin{pmatrix}
0 & 0 & 0 & 0\\
0 & 0 & 1 & i\\
0 & 1 & 0 & 0\\
0 & i & 0 & 0
\end{pmatrix},
\end{equation*}
one has $\rank M=2$, $M^2\neq0$, and $M^3=0$.
Thus, both the nilpotency exponent and the rank bound in Lemma~\ref{Lem2.2} are sharp for $n=4$.

$u$ cannot assume the form \eqref{Eq9} in $\C^4$, as the Hessian of any function of that form has rank at most one.
Further, $\frac{1}{4}u^2$ and $e^u$ satisfy $\sum^4_{j=1}u^2_{z_j}=u^h$ for $h=1$ and $h=2$, respectively.
If $\frac{1}{4}u^2=\frac{1}{4}(\sigma^Tz+F(\tau^Tz))^2$, then $u=\pm(\sigma^Tz+F(\tau^Tz))$, contradicting $\rank M=2$.
The quadratic alternatives for $h=1$ are excluded noting $\frac{1}{4}u^2$ clearly is not a polynomial.
If $e^u=e^{\sigma^Tz}F(\tau^Tz)$ with $\tau\neq0$, then $F$ is zero-free and $F=e^G$ for some entire function $G$ on $\C$.
Consequently, $u=\sigma^Tz+G(\tau^Tz)$ up to an additive constant, giving exactly the same contradiction.
Therefore, none of the classifications in Theorem~\ref{Thm1.1} extends directly to dimension four.
\end{example}

\begin{acknowledgments}
Qi Han is grateful to Professor Dmitry Khavinson for bringing \cite{dK2} into his attention and for kindly sharing a prepublication version of the book \cite{KL}, and gratefully acknowledges financial support from the Simons Foundation (Award No.~1036702) through the Society for Industrial and Applied Mathematics (SIAM).

Jingbo Liu gratefully acknowledges financial support from the Mary Beth Ruskai Research Fund for Women and the National Science Foundation (Award No.~2532983).

The authors found Example~\ref{Exm5.5} independently of an anonymous referee of the work \cite{NAH}, whom they thank for also pointing out essentially the same counterexample.
\end{acknowledgments}

\end{document}